\documentclass[12pt,reqno]{amsart}
\usepackage[T1]{fontenc}
\usepackage{lmodern}
\usepackage{amsmath,amssymb,amsthm,mathtools}
\usepackage{microtype}
\usepackage[margin=3cm]{geometry}
\usepackage{hyperref}
\hypersetup{colorlinks=true,linkcolor=blue!45!black,citecolor=blue!45!black,urlcolor=blue!45!black}
\usepackage{xcolor}

\numberwithin{equation}{section}
\newtheorem{theorem}{Theorem}[section]
\newtheorem{lemma}[theorem]{Lemma}

\newtheorem{corollary}[theorem]{Corollary}
\theoremstyle{remark}

\newcommand{\CC}{\mathbb C}
\newcommand{\ZZ}{\mathbb Z}
\newcommand{\HH}{\mathcal H}
\newcommand{\He}{\mathcal G}
\let\Re\relax
\DeclareMathOperator{\Re}{Re}

\title{Strange identities for torus knots}
\author{Diego Chicharro Gordo}
\address{Department of Mathematics, King's College London, London, WC2R 2LS, UK}
\email{diego.chicharro@kcl.ac.uk}
\date{October 15, 2026}

\begin{document}

\begin{abstract}
We prove a strange identity for every positive torus knot. At each root of unity, the Taylor expansion of its canonical Habiro element agrees to all orders with the radial asymptotic expansion of an explicit partial theta function. This extends Park's perturbative identity at \(q=1\) to all roots of unity. We also prove strict positivity of the generalized Fishburn coefficients for three substitutions, resolving the first part of a conjecture of Goswami, Jha, Kim and Osburn.
\end{abstract}

\maketitle

\section{Introduction}

The Kontsevich--Zagier series
\begin{equation}\label{eq:KZ}
F(q)=\sum_{r\geq0}(q;q)_r,
\qquad
(q;q)_r=\prod_{j=1}^{r}(1-q^j),
\end{equation}
terminates at every root of unity, although it diverges for $0<|q|<1$. Zagier's strange identity \cite{Zagier2001,Zagier} relates this series to a partial theta function:
\begin{equation}\label{eq:Zagier-strange}
F(q)\ \text{``$=$''}\ -\frac12\sum_{n\geq1}n\left(\frac{12}{n}\right)q^{(n^2-1)/24}.
\end{equation}
Here the quotation marks indicate that, at every root of unity, the Taylor expansion of the left-hand side agrees to all orders with the radial asymptotic expansion of the right-hand side. For the positive trefoil $T(2,3)$, the Kashaev invariant in our normalization is $\zeta F(\zeta)$ at a root of unity $\zeta$ \cite[(1.6)]{BijaouiEtAl}. Costin and Garoufalidis \cite{CostinGaroufalidis} studied the resurgence of $F$.

For every positive torus knot $T(s,t)$, Hikami and Kirillov \cite[(23)]{HikamiKirillov} expressed the value of the Kashaev invariant at $e^{2\pi i/N}$ in terms of an Eichler integral of a Virasoro minimal-model character. Goswami and Osburn \cite{GoswamiOsburn} studied the quantum modularity of related partial theta series, and Folsom \cite{Folsom} obtained quantum Jacobi transformation laws. Earlier work on colored Jones polynomials of torus knots includes Morton's formula \cite{Morton}, asymptotic analyses \cite{KashaevTirkkonen,HikamiAsymptotic,DuboisKashaev}, and difference equations \cite{HikamiDifference}. Gukov and Manolescu \cite[Theorem~1.3]{GukovManolescu} obtained an explicit two-variable series $F^{\mathrm{GM}}_{T(s,t)}(u,q)$ for every positive torus knot. Its specialization
\begin{equation}\label{eq:GM-specialization}
\lim_{u\to1}\frac{F^{\mathrm{GM}}_{T(s,t)}(u,q)}{u^{1/2}-u^{-1/2}}=\Theta_{s,t}(q),\qquad |q|<1,
\end{equation}
is precisely the partial theta series appearing in our main theorem.

Park \cite[Section~6]{Park} proved a perturbative strange identity at $q=1$ for every positive braid knot and asked whether it extends to other roots of unity. For positive torus knots, \eqref{eq:GM-specialization} identifies the partial theta series in Park's identity with $\Theta_{s,t}$. All-orders identities at arbitrary roots were already known for certain families. Hikami \cite{Hikami2006} proved such identities for $T(2,2m+1)$. Hikami and Kirillov \cite{HikamiKirillovSlater} studied the family $T(3,2^k)$, in particular $T(3,4)$, and Bijaoui--Boden--Myers--Osburn--Rushworth--Tronsgard--Zhou \cite[Theorem~2.4]{BijaouiEtAl} proved the all-roots identity for this family. Lovejoy \cite{LovejoyBailey} gave a construction using Bailey pairs that includes Hikami's identities.

Crew, Fantini, Goswami, Osburn and Wheeler \cite{CrewEtAl} proved resurgence and median-summation results for Habiro elements satisfying such strange identities. They applied these results to $T(2,2m+1)$ and $T(3,2^k)$ and identified the general torus-knot identity as the missing step in their argument. Han, Li, Sauzin and Sun \cite{HanLiSauzinSun} studied resurgence for partial theta series with periodic coefficients.

Let $H_{T(s,t)}$ denote the canonical Habiro element of $T(s,t)$ for coprime integers $s,t\geq2$. Our first theorem gives
\begin{equation}\label{eq:intro-main}
H_{T(s,t)}(q)\ \text{``$=$''}\ \Theta_{s,t}(q).
\end{equation}
Thus the identification with $\Theta_{s,t}$ extends to every Taylor coefficient at each root of unity. Our second theorem concerns the generalized Fishburn numbers. Goswami, Jha, Kim and Osburn \cite{GoswamiJhaKimOsburn} studied their asymptotics and conjectured strict positivity for three substitutions in the family $T(3,2^k)$. We prove this positivity in every degree for every positive torus knot.

At a root $\zeta$ of order $M$, Habiro's cyclotomic expansion shows that, for $M\mid N$, the coefficient of $h^p$ in $J_N(T(s,t);\zeta e^h)$ is a polynomial in $N^2$. Its constant term is the corresponding Habiro coefficient. We compute it from the Rosso--Jones formula using a formal heat operator. The interpretation of the Kashaev invariant at color zero goes back to Huynh and L\^e \cite{HuynhLe}.

\section{Statement of results}

We use the reduced, zero-framed colored Jones polynomial $J_N(K;q)$, normalized by $J_N(\text{unknot};q)=1$.  Its cyclotomic expansion, due to Habiro \cite{HabiroQuantum,HabiroWRT}, is
\begin{equation}\label{eq:HabiroJ}
 J_N(K;q)=\sum_{r=0}^{N-1} C_r(K;q)(q^{1+N};q)_r(q^{1-N};q)_r,
 \qquad C_r(K;q)\in\ZZ[q^{\pm1}],
\end{equation}
where $(a;q)_r=\prod_{j=0}^{r-1}(1-aq^j)$.  Its canonical Habiro element is
\begin{equation}\label{eq:HabiroH}
 H_K(q)=\sum_{r\geq0}C_r(K;q)(q;q)_r^2\in\HH:=\varprojlim_{r\geq1}\ZZ[q]/((q;q)_r).
\end{equation}
Since $q$ is a unit in each quotient $\ZZ[q]/((q;q)_r)$, Laurent polynomials define elements of $\HH$; the series in \eqref{eq:HabiroH} converges in this completion. The Habiro element admits a formal Taylor expansion at every root of unity.  At a primitive $N$th root of unity $\zeta_N$,
\begin{equation}\label{eq:Kashaev}
 H_K(\zeta_N)=J_N(K;\zeta_N).
\end{equation}
Habiro's injectivity theorem for evaluation at roots of unity \cite[Theorem~6.2]{HabiroCyclotomic} shows that these values characterize $H_K$ uniquely in $\HH$. Thus, after matching the Jones normalization, it agrees with the Habiro-valued Kashaev invariant of Huynh--L\^e \cite[Theorem~2]{HuynhLe} and with other Habiro constructions having the same values. Each formal Taylor expansion also determines the Habiro element uniquely \cite[Theorem~5.2]{HabiroCyclotomic}.

Fix coprime integers $s,t\geq2$ and set
\begin{equation}\label{eq:constants}
 \begin{aligned}
 A&=st, & a&=A-s-t,\\
 g&=\frac{(s-1)(t-1)}2, &
 \alpha&=g-\frac{a^2}{4A}=\frac{A^2-s^2-t^2}{4A}.
 \end{aligned}
\end{equation}
Here $g$ is the genus of $T(s, t)$. Define the $2A$-periodic function
\begin{equation}\label{eq:chi}
 \chi_{s,t}(n)=\begin{cases}
 1,& n\equiv\pm(A-s-t)\pmod{2A},\\
 -1,& n\equiv\pm(A-s+t)\pmod{2A},\\
 0,&\text{otherwise},
 \end{cases}
\end{equation}
and the absolutely convergent series
\begin{equation}\label{eq:theta}
 \Theta_{s,t}(q)=-\frac12\sum_{n\geq1}n\chi_{s,t}(n)
 q^{\alpha+n^2/(4A)},\qquad |q|<1.
\end{equation}
The exponents in \eqref{eq:theta} are nonnegative integers on the support of $\chi_{s,t}$. 

We write $U(q)\,\text{``$=$''}\,V(q)$ when, at each root of unity $\zeta$, the formal Taylor expansion of $U(\zeta e^{-\varepsilon})$ and the radial asymptotic expansion of $V(\zeta e^{-\varepsilon})$ agree to all orders as $\varepsilon\to0^+$.

\begin{theorem}\label{thm:main}
For every positive torus knot $T(s,t)$ with $\gcd(s,t)=1$ and $s,t\geq2$,
\begin{equation}\label{eq:main}
 H_{T(s,t)}(q)\ \text{``$=$''}\ \Theta_{s,t}(q)
 =-\frac12\sum_{n\geq1}n\chi_{s,t}(n)
 q^{(n^2+A^2-s^2-t^2)/(4A)}.
\end{equation}
\end{theorem}

Write $\zeta=e^{2\pi i b/M}$ with $0\le b<M$ and $\gcd(b,M)=1$, taking $M=1$ and $b=0$ at $\zeta=1$. For rational $u$, put $\zeta^u=e^{2\pi i bu/M}$. Define
\begin{equation}\label{eq:phi}
 \varphi_\zeta(n)=\chi_{s,t}(n)\zeta^{n^2/(4A)},\qquad
 L(z,\varphi_\zeta)=\sum_{n\geq1}\frac{\varphi_\zeta(n)}{n^z}\quad(\Re z>1).
\end{equation}
The function $\varphi_\zeta$ has period $2AM$ and mean zero, as shown in Section~\ref{sec:periodic}. Consequently $L(z,\varphi_\zeta)$ is entire.

\begin{corollary}\label{cor:coeff}
The formal Taylor expansion of the Habiro element $H_{T(s,t)}$ at $\zeta$ is
\begin{equation}\label{eq:coef}
 H_{T(s,t)}(\zeta e^h)
 =-\frac{\zeta^\alpha e^{\alpha h}}2
 \sum_{j\geq0}\frac{h^j}{(4A)^j j!}L(-2j-1,\varphi_\zeta)
 \qquad\text{in }\CC[[h]].
\end{equation}
\end{corollary}

At any root of unity, the special values in Corollary~\ref{cor:coeff} are finite linear combinations of Dirichlet $L$-values: separate the terms according to $d=\gcd(n,P)$, where $P=2AM$, and apply character orthogonality modulo $P/d$. At $\zeta=1$, the formula simplifies. Put $a'=A-s+t$. Since $a$ and $a'$ are coprime to $2A$, character orthogonality gives
\begin{equation}\label{eq:DirichletDecomposition}
 L(z,\chi_{s,t})=\frac{2}{\phi(2A)}
 \sum_{\substack{\psi\bmod 2A\\\psi(-1)=1}}
 \bigl(\overline{\psi(a)}-\overline{\psi(a')}\bigr)L(z,\psi),
\end{equation}
where $\phi$ is Euler's totient function.  Thus the expansion at $q=1$ involves only the values $L(-2j-1,\psi)$ for even Dirichlet characters $\psi$.

The following consequence of Theorem~\ref{thm:main} uses the resurgence results of Crew, Fantini, Goswami, Osburn and Wheeler \cite[Theorems~1.2 and~1.4]{CrewEtAl}. For a formal series $F(x)=\sum_{n\ge0}a_nx^{-n}$, we use the Borel transform
\[
 \mathcal B F(p)=\sum_{n\ge1}\frac{a_n}{(n-1)!}p^{n-1}.
\]
The lateral Borel sums are $a_0+\int_{\gamma_\pm}e^{-px}\mathcal B F(p)\,dp$, where $\gamma_\pm$ pass above and below the singularities on the positive real Borel axis, respectively. The median sum is the arithmetic mean of the two lateral sums, as in \cite[Eq.~(1.3)]{CrewEtAl}. 

\begin{corollary}\label{cor:resurgence}
For every positive torus knot $T(s,t)$, the formal series
\[
F_{s,t}(x)=-2e^{\alpha/x}H_{T(s,t)}(e^{-1/x})\in\CC[[x^{-1}]]
\]
has a resurgent Borel transform. Its median Borel sum $F^{\mathrm{med}}_{s,t}(x)$ is holomorphic for $\Re x>0$ and has radial limits at every point of $(2\pi i)^{-1}\mathbb Q$. For $r\in\mathbb Q\setminus\{0\}$,
\begin{equation}\label{eq:resurgent-boundary}
F^{\mathrm{med}}_{s,t}\!\left(-\frac1{2\pi ir}\right)=-2e^{-2\pi ir\alpha}H_{T(s,t)}(e^{2\pi ir}).
\end{equation}
In particular, the resurgence and median-boundary assertions of the Costin--Garoufalidis conjecture hold for all positive torus knots, in the sense of \cite{CrewEtAl}.
\end{corollary}

Set $P_{s,t}(q)=q^{-g}H_{T(s,t)}(q)$. The substitutions in the next theorem are taken in the formal Taylor expansion at $q=1$.

\begin{theorem}\label{thm:positive}
For every positive torus knot $T(s,t)$, all coefficients of the three series
\begin{equation}\label{eq:fishburn-substitutions}
 P_{s,t}(1-X),\qquad
 P_{s,t}\!\left(\frac1{1+X}\right),\qquad
 P_{s,t}\!\left(\frac{1-X}{1+X}\right)
\end{equation}
are strictly positive integers.
\end{theorem}

For example, the reciprocal substitution for $T(3,5)$ gives
\[
 P_{3,5}\!\left(\frac1{1+X}\right)
 =1+4X+14X^2+68X^3+439X^4+O(X^5).
\]
For $(s,t)=(3,2^r)$, $r\ge1$, the expansion of $P_{s,t}$ at $q=1$ agrees with that of $\mathcal F_r$ in \cite[(3.5)--(3.6)]{GoswamiJhaKimOsburn}, since $\alpha-g=-a^2/(4A)$. Goswami, Jha, Kim and Osburn proved positivity in every degree for the first substitution when $1\le r\le500$ and eventual positivity for each fixed $r$ for the other two substitutions \cite[Remark~3.2 and Section~4]{GoswamiJhaKimOsburn}. Theorem~\ref{thm:positive} proves part~(1) of their Conjecture~4.1. In the trefoil case $P_{2,3}=F$, and $F(1/(1+X))$ is the generating function for primitive Fishburn matrices by size \cite[Section~2.2]{HwangJin}.

\section{The knot-theoretic calculation}

\subsection{Extraction from the cyclotomic expansion}

We first recover the Taylor coefficients of the Habiro element from those of the colored Jones polynomials.  This allows us to use the Rosso--Jones formula without having to compute the cyclotomic coefficients $C_r(K;q)$ explicitly.

\begin{lemma}\label{lem:colorzero}
Let $K$ be a knot, let $\zeta$ be a primitive $M$th root of unity, and fix $p\geq0$. As $N$ ranges over all positive multiples of $M$, the coefficient $[h^p]J_N(K;\zeta e^h)$ is a fixed polynomial in $N^2$ of degree at most $\lfloor p/2\rfloor$, whose constant term equals $[h^p]H_K(\zeta e^h)$.
\end{lemma}
\begin{proof}
Suppose $M\mid N$ and put $q=\zeta e^h$.  Each factor in \eqref{eq:HabiroJ} satisfies
\begin{align}\label{eq:factor}
 (1-q^{j+N})(1-q^{j-N})
 &=(1-q^j)^2-q^j(e^{Nh}+e^{-Nh}-2),\\
 e^{Nh}+e^{-Nh}-2&=\sum_{k\geq1}\frac{2N^{2k}h^{2k}}{(2k)!}.\notag
\end{align}
For $M\mid j$, this factor is divisible by $h^2$ in $\CC[N^2][[h]]$.  Hence the $r$th summand of \eqref{eq:HabiroJ} vanishes to order at least $2\lfloor r/M\rfloor$.  The coefficient of $h^p$ therefore receives contributions only from $r<M(\lfloor p/2\rfloor+1)$, a bound independent of $N$.  We may sum over this entire range for every positive multiple $N$ of $M$. Indeed, when $r\ge N$ the factor with $j=N$ contains $1-q^{N-N}=0$. The resulting fixed finite sum has coefficients polynomial in $N^2$ by \eqref{eq:factor}. Every term involving $N^{2k}$ has $h$-order at least $2k$, so the degree in $N^2$ is at most $\lfloor p/2\rfloor$.

To take the constant term in $N^2$, replace each factor in \eqref{eq:factor} by $(1-q^j)^2$ since the other terms are divisible by $N^2$.  The resulting finite sum is exactly $[h^p]H_K(\zeta e^h)$.
\end{proof}
In particular, the coefficient of $h^p$ in $H_K(\zeta e^h)$ can be recovered by polynomial interpolation from the colors $M,2M,\ldots,(\lfloor p/2\rfloor+1)M$. Evaluation at color zero will always mean this algebraic extraction of a constant coefficient.

\subsection{The Rosso--Jones formula and the Gaussian operator}

Fix $\zeta=e^{2\pi ib/M}$ and choose $N=4Mk$ with $k\geq1$. By Lemma~\ref{lem:colorzero}, these colors suffice to determine the constant term in $N^2$. For $j\in\tfrac12+\ZZ$, put
\begin{equation}\label{eq:Ep}
E_+(j)=Aj^2-(s+t)j+\frac12,\qquad E_-(j)=Aj^2-(s-t)j-\frac12.
\end{equation}
In our normalization, the Rosso--Jones formula \cite{RossoJones} takes the form given in \cite[(3.1)]{HikamiLovejoy},
\begin{equation}\label{eq:RJ}
J_N(T(s,t);q)=\frac{q^{A(1-N^2)/4}}{q^{N/2}-q^{-N/2}}\sum_{j=-(N-1)/2}^{(N-1)/2}\bigl(q^{E_+(j)}-q^{E_-(j)}\bigr),
\end{equation}
where the sum is taken in steps of $1$.

Substitute $q=\zeta e^h$. Since $4M\mid N$, we have $\zeta^{N/2}=\zeta^{-N/2}=\zeta^{-AN^2/4}=1$. Consequently,
\[
J_N(T(s,t);\zeta e^h)
=\frac{\zeta^{A/4}e^{A(1-N^2)h/4}}{2\sinh(Nh/2)}\sum_j\left(\zeta^{E_+(j)}e^{hE_+(j)}-\zeta^{E_-(j)}e^{hE_-(j)}\right).
\]
Completing the squares gives
\begin{equation}\label{eq:squares}
\frac A4+E_\pm(j)=\alpha+\frac{(2Aj-(s\pm t))^2}{4A}
\end{equation}
and therefore
\begin{equation}\label{eq:RJ-expanded}
J_N(T(s,t);\zeta e^h)
=\frac{\zeta^{A/4}e^{\alpha h-AN^2h/4}}{2\sinh(Nh/2)}\sum_j\left(\zeta^{E_+(j)}e^{hc_+(j)^2/(4A)}-\zeta^{E_-(j)}e^{hc_-(j)^2/(4A)}\right)
\end{equation}
where $c_\pm(j)=2Aj-(s\pm t)$.

To encode the quadratic exponentials in \eqref{eq:RJ-expanded}, define
\[
S_N(x)=\sum_j\left(\zeta^{E_+(j)}e^{c_+(j)x}-\zeta^{E_-(j)}e^{c_-(j)x}\right).
\]
To evaluate this sum, divide the summation range into residue classes modulo $M$. For $0\leq r<M$, define
\begin{equation}\label{eq:omegav}
j_r=r+\frac12,\qquad \omega_{\pm,r}=\zeta^{E_\pm(j_r)},\qquad v_{\pm,r}=2Aj_r-AM-(s\pm t).
\end{equation}
Every index in the sum can be written uniquely as $j=j_r+M\ell$, where $-2k\leq\ell<2k$. Moreover,
\[
E_\pm(j_r+M\ell)-E_\pm(j_r)=M\ell\bigl(2Aj_r+AM\ell-(s\pm t)\bigr),
\]
so that $\zeta^{E_\pm(j_r+M\ell)}=\omega_{\pm,r}$. Since $c_\pm(j_r+M\ell)=2Aj_r-(s\pm t)+2AM\ell$, we obtain
\[
S_N(x)=\sum_{r=0}^{M-1}\left(\omega_{+,r}e^{c_+(j_r)x}-\omega_{-,r}e^{c_-(j_r)x}\right)\sum_{\ell=-2k}^{2k-1}e^{2AM\ell x}.
\]
The inner sum is geometric. Using $N=4Mk$ gives
\begin{equation}\label{eq:geometric}
\sum_{\ell=-2k}^{2k-1}e^{2AM\ell x}=e^{-AMx}\frac{\sinh(ANx)}{\sinh(AMx)}.
\end{equation}
Hence
\[
S_N(x)=\frac{\sinh(ANx)}{\sinh(AMx)}\sum_{r=0}^{M-1}\left(\omega_{+,r}e^{v_{+,r}x}-\omega_{-,r}e^{v_{-,r}x}\right).
\]
Let us introduce
\begin{equation}\label{eq:G}
G_M(x)=\frac{1}{\sinh(AMx)}\sum_{r=0}^{M-1}\left(\omega_{+,r}e^{v_{+,r}x}-\omega_{-,r}e^{v_{-,r}x}\right),
\end{equation}
so that
\begin{equation}\label{eq:SN-factor}
S_N(x)=\sinh(ANx)G_M(x).
\end{equation}

We check that $G_M$ is analytic at the origin. Since the colored Jones polynomial is a Laurent polynomial, it is regular at $q=\zeta$. The denominator in \eqref{eq:RJ} vanishes there, and hence its numerator also vanishes:
\[
S_N(0)=\sum_j\left(\zeta^{E_+(j)}-\zeta^{E_-(j)}\right)=0.
\]
Each residue class occurs $N/M=4k$ times, so
\[
S_N(0)=\frac NM\sum_{r=0}^{M-1}(\omega_{+,r}-\omega_{-,r}).
\]
Thus the numerator of $G_M(x)$ vanishes at $x=0$. As $\sinh(AMx)$ has a simple zero there, $G_M$ is analytic at the origin.

Let $\He_h$ denote the formal heat operator
\begin{equation}\label{eq:heat}
 \He_h=\exp\!\left(\frac{h}{4A}\partial_x^2\right).
\end{equation}
It acts coefficientwise in $h$ on analytic germs in $x$. Related Gaussian methods occur in the asymptotic analysis of torus knots \cite{KashaevTirkkonen,HikamiAsymptotic,DuboisKashaev}. On exponentials we have
\[
\left[\He_h(e^{cx})\right]_{x=0}=e^{hc^2/(4A)}.
\]
Applying this identity term by term to $S_N(x)$ and using \eqref{eq:SN-factor}, equation \eqref{eq:RJ-expanded} becomes
\begin{equation}\label{eq:RJ-heat}
J_N(T(s,t);\zeta e^h)
=\frac{\zeta^{A/4}e^{\alpha h}}{2\sinh(Nh/2)}e^{-AN^2h/4}
\left[\He_h\bigl(\sinh(ANx)G_M(x)\bigr)\right]_{x=0}.
\end{equation}

\subsection{Evaluation at color zero}

After cancellation of $N$ in \eqref{eq:RJ-heat}, each coefficient of $h$ is polynomial in $N^2$. Indeed, $(Nh)/(2\sinh(Nh/2))$ is a power series in $(Nh)^2$, and at order $h^j$ the heat operator uses only the $2j$th derivative at $x=0$. Since \eqref{eq:RJ-heat} holds for every positive multiple of $4M$, Lemma~\ref{lem:colorzero} identifies its constant term in $N^2$ with $H_{T(s,t)}(\zeta e^h)$. Keeping the terms linear in $N$ in the two hyperbolic sines gives
\[
 H_{T(s,t)}(\zeta e^h)=\zeta^{A/4}e^{\alpha h}\frac{A}{h}\bigl[\He_h(xG_M(x))\bigr]_{x=0}.
\]
For any analytic germ $f$, the identity $(xf)^{(2j)}(0)=2j f^{(2j-1)}(0)$ for $j\ge1$ gives
\[
 \bigl[\He_h(xf(x))\bigr]_{x=0}=\frac{h}{2A}\bigl[\partial_x\He_h f(x)\bigr]_{x=0}.
\]
Only the odd part of $G_M$ contributes to the derivative, so
\begin{equation}\label{eq:HD}
 H_{T(s,t)}(\zeta e^h)
 =\zeta^{A/4}e^{\alpha h}
 \left[\partial_x\He_hD_M(x)\right]_{x=0},
\end{equation}
where $2D_M$ is the odd part of $G_M$. Explicitly, 
\begin{equation}\label{eq:D}
 D_M(x)=\frac{1}{2\sinh(AMx)}\sum_{r=0}^{M-1}
 \left(\omega_{+,r}\cosh(v_{+,r}x)-
       \omega_{-,r}\cosh(v_{-,r}x)\right).
\end{equation}

\section{Periodic generating functions and asymptotics}\label{sec:periodic}

\subsection{The generating function of the periodic coefficients}

To identify \eqref{eq:HD} with the partial theta series, we express $D_M$ through the generating function of $\varphi_\zeta$:
\begin{equation}\label{eq:Fkernel}
 F_\zeta(x)=\sum_{n\geq1}\varphi_\zeta(n)e^{-nx}\qquad(\Re x>0).
\end{equation}
Since the function $\chi_{s,t}$ has period $2A$, and 
\begin{equation}\label{eq:periodphase}
 \frac{(n+P)^2-n^2}{4A}=Mn+AM^2\in M\ZZ,
\end{equation}
it follows that $\varphi_\zeta$ has period $P=2AM$. Let
\begin{equation}\label{eq:npm}
 a_+=A-s-t,\quad a_-=A-s+t,\quad
 n_{\pm,r}=2Ar+a_\pm \quad(0\leq r<M).
\end{equation}
Note that $0<a_+<a_-<2A$, and the four classes $\pm a_+,\pm a_-$ are distinct modulo $2A$ by coprimality.  Their representatives in the interval $[1,P]$ are $n_{\pm,r}$ and $P-n_{\pm,r}$.  Moreover,
\begin{equation}\label{eq:reflection}
 \frac{(P-n)^2-n^2}{4A}=AM^2-Mn\in M\ZZ,
\end{equation}
so the phase $\zeta^{n^2/(4A)}$ is unchanged by $n\mapsto P-n$.  Each pair of progressions contributes
\begin{equation}\label{eq:pair}
 \sum_{\ell\ge0}\left(e^{-(n+P\ell)x}+e^{-(P-n+P\ell)x}\right)
 =\frac{\cosh((P/2-n)x)}{\sinh(Px/2)}.
\end{equation}
Consequently,
\begin{equation}\label{eq:Fclosed}
 \begin{aligned}
 F_\zeta(x)=\frac1{\sinh(AMx)}\sum_{r=0}^{M-1}\bigg(&\zeta^{n_{+,r}^2/(4A)}\cosh((AM-n_{+,r})x)\\
 &-\zeta^{n_{-,r}^2/(4A)}\cosh((AM-n_{-,r})x)\bigg).
 \end{aligned}
\end{equation}

The definitions give
\begin{equation}\label{eq:twoidentities}
 n_{\pm,r}-AM=v_{\pm,r},\qquad
 \zeta^{A/4}\omega_{\pm,r}
 =\zeta^\alpha\zeta^{n_{\pm,r}^2/(4A)}
\end{equation}
by \eqref{eq:omegav}, \eqref{eq:npm}, and \eqref{eq:squares}.  Comparing \eqref{eq:Fclosed} and \eqref{eq:D}, we obtain
\begin{equation}\label{eq:key}
 \zeta^{A/4}D_M(x)=\frac{\zeta^\alpha}{2}F_\zeta(x).
\end{equation}

\subsection{Dirichlet special values and the Habiro expansion}
By \eqref{eq:key}, $F_\zeta$ extends analytically to $x=0$.  Periodicity also gives
\begin{equation}\label{eq:rationalF}
 F_\zeta(x)=\frac{\sum_{n=1}^{P}\varphi_\zeta(n)e^{-nx}}{1-e^{-Px}}.
\end{equation}
The denominator has a simple zero at $x=0$, so analyticity forces $\sum_{n=1}^P\varphi_\zeta(n)=0$. Thus $L(z,\varphi_\zeta)$ is entire by \cite[Lemma~3.2]{AhlgrenKimLovejoy}.

Writing $\zeta_H$ for the Hurwitz zeta function, we apply the expansion
\[
 \frac{e^{-ux}}{1-e^{-x}}=\frac1x+\sum_{k\ge0}\frac{(-1)^k}{k!}\zeta_H(-k,u)x^k
\]
to \eqref{eq:rationalF} with $x\mapsto Px$ and $u=n/P$. The pole terms cancel and the Hurwitz-zeta expression for $L(z,\varphi_\zeta)$ in \cite[(3.3)]{AhlgrenKimLovejoy} gives
\begin{equation}\label{eq:moment}
 F_\zeta^{(m)}(0)=(-1)^m L(-m,\varphi_\zeta).
\end{equation}

Substituting \eqref{eq:key} into \eqref{eq:HD}, expanding the heat operator, and applying \eqref{eq:moment} with $m=2j+1$ gives
\begin{equation}\label{eq:H-expansion}
      H_{T(s,t)}(\zeta e^h)
      =\frac{\zeta^\alpha e^{\alpha h}}2
      \sum_{j\ge0}\frac{h^j}{(4A)^j j!}F_\zeta^{(2j+1)}(0)
      =-\frac{\zeta^\alpha e^{\alpha h}}2
      \sum_{j\ge0}\frac{h^j}{(4A)^j j!}L(-2j-1,\varphi_\zeta).
\end{equation}
This proves Corollary~\ref{cor:coeff}.

\subsection{Radial asymptotics}

\begin{proof}[Proof of Theorem~\ref{thm:main}]
At $q=\zeta e^{-\varepsilon}$, with $\varepsilon>0$, we have
\begin{equation}\label{eq:thetaeps}
 \Theta_{s,t}(\zeta e^{-\varepsilon})
 =-\frac{\zeta^\alpha e^{-\alpha\varepsilon}}2
  \sum_{n\geq1}n\varphi_\zeta(n)e^{-\varepsilon n^2/(4A)}.
\end{equation}
Since $\varphi_\zeta$ is periodic of mean zero, the expansion in the proof of \cite[Proposition~3.1]{AhlgrenKimLovejoy}, with $C=\varphi_\zeta$, $\nu=1$ and $b=4A$, gives
\[
 \sum_{n\ge1}n\varphi_\zeta(n)e^{-\varepsilon n^2/(4A)}
 \sim \sum_{j\ge0}\frac{(-\varepsilon)^j}{(4A)^j j!}L(-2j-1,\varphi_\zeta)
 \qquad(\varepsilon\to0^+).
\]
Multiplication by the prefactor in \eqref{eq:thetaeps} gives \eqref{eq:coef} with $h=-\varepsilon$.
\end{proof}

\section{Positivity of generalized Fishburn coefficients}\label{sec:positivity}

We work with the formal expansion at $q=1$. It is enough to establish positivity for the reciprocal substitution $q=1/(1+X)$: replacing $X$ by $X/(1-X)$ or $2X/(1-X)$ then gives $q=1-X$ or $q=(1-X)/(1+X)$, respectively. Both substitutions have nonnegative coefficients and a positive linear term, so they preserve strict positivity.

\subsection{A criterion for the reciprocal substitution}

Let $U(q)\in\mathbb R[[q-1]]$ be a formal power series at $q=1$. In the application below, $U$ is the Taylor expansion of $P_{s,t}(q)=q^{-g}H_{T(s,t)}(q)\in\HH$ at $q=1$. All substitutions below are formal; in particular, $q=e^{-u}$ and $q=1/(1+X)$ give series in $\mathbb R[[u]]$ and $\mathbb R[[X]]$, respectively. Suppose that
\begin{equation}\label{eq:positive-moments}
U(e^{-u})=C e^{\lambda u}\sum_{j\ge0}D_j\frac{u^j}{j!},\qquad C>0,\quad \lambda\ge0,\quad D_0=1.
\end{equation}
Put $\delta=\lambda-\lfloor\lambda\rfloor\in[0,1)$.

\begin{lemma}\label{lem:positive-moments}
Suppose that, for every $j\ge1$,
\begin{equation}\label{eq:moment-bound}
D_j\ge S_jD_{j-1},\qquad S_j:=\sum_{i=1}^j(i-\delta)=\frac{j(j+1)}2-j\delta.
\end{equation}
Then every coefficient of $U(1/(1+X))$ is strictly positive.
\end{lemma}

\begin{proof}
Since $S_j>0$ and $D_0=1$, the hypothesis implies $D_j>0$ for all $j$. Introduce an auxiliary indeterminate $Y$ and define the linear functional $\mathcal L:\mathbb R[Y]\to\mathbb R$ by $\mathcal L(Y^j)=D_j$. We extend $\mathcal L$ to $\mathbb R[Y][[X]]$ by applying it to each coefficient of $X$. Substituting $u=\log(1+X)$ in \eqref{eq:positive-moments}, we obtain
\[
\begin{aligned}
U\!\left(\frac1{1+X}\right)
&=C(1+X)^\lambda\sum_{j\ge0}D_j\frac{\log(1+X)^j}{j!}\\
&=C(1+X)^{\lfloor\lambda\rfloor}\mathcal L\bigl((1+X)^{Y+\delta}\bigr).
\end{aligned}
\]
The first factor has nonnegative coefficients and constant term $1$; it is therefore enough to show that the second factor has strictly positive coefficients.

Note that
\[
(1+X)^{Y+\delta}:=\exp\bigl((Y+\delta)\log(1+X)\bigr)=\sum_{m\ge0}\binom{Y+\delta}{m}X^m\in\mathbb R[Y][[X]].
\]
Therefore, setting $a_i=i-\delta>0$ for $1\le i\le m$, we have
\[
\begin{aligned}
(m+1)!\,[X^{m+1}]\mathcal L\bigl((1+X)^{Y+\delta}\bigr)
&=\mathcal L\!\left((Y+\delta)\prod_{i=1}^m(Y-a_i)\right)\\
&=\sum_{j=0}^m(-1)^{m-j}b_{m,j}E_j,
\end{aligned}
\]
where $b_{m,j}>0$ and $E_j$ are defined by
\[
\prod_{i=1}^m(Y+a_i)=\sum_{j=0}^m b_{m,j}Y^j,\qquad E_j:=\mathcal L((Y+\delta)Y^j)=D_{j+1}+\delta D_j.
\]
The claim will then follow if we prove that
\begin{equation}\label{b-E-inequality}
b_{m,j}E_j>b_{m,j-1}E_{j-1}\qquad(1\le j\le m).
\end{equation}

First, the hypothesis gives
\begin{equation}\label{eq:E-inequality}
E_j=D_{j+1}+\delta D_j\ge S_{j+1}D_j+\delta S_jD_{j-1}>S_j(D_j+\delta D_{j-1})=S_jE_{j-1}.
\end{equation}
Each monomial in $b_{m,j-1}$ is indexed by a subset $I\subseteq\{1,\ldots,m\}$ of size $m-j+1$. Such a subset contains an index $i\le j$, and deleting $i$ gives a term of $b_{m,j}$. Thus each monomial of $b_{m,j-1}$ occurs in $(a_1+\cdots+a_j)b_{m,j}$. All terms are nonnegative, so $b_{m,j-1}\le S_jb_{m,j}$. Together with \eqref{eq:E-inequality}, this proves \eqref{b-E-inequality}. Pairing adjacent terms in the alternating sum, starting from the highest degree, proves strict positivity.
\end{proof}

\subsection{The torus-knot coefficients}

\begin{proof}[Proof of Theorem~\ref{thm:positive}]
At $\zeta=1$, equation \eqref{eq:Fclosed} becomes
\[
F_1(x)=\frac{\cosh((s+t)x)-\cosh((s-t)x)}{\sinh(Ax)}=\frac{2\sinh(sx)\sinh(tx)}{\sinh(Ax)}.
\]
Define $K(y)=\sum_{j\ge0}c_jy^{2j}$ by
\[
F_1(iy)=2iyK(y),\qquad K(y)=\frac{\sin(sy)\sin(ty)}{y\sin(Ay)}.
\]
Then $F_1^{(2j+1)}(0)=2(-1)^j(2j+1)!c_j$, and~\eqref{eq:H-expansion} with $h=-u$ reads
\[
H_{T(s,t)}(e^{-u})
=\frac{e^{-\alpha u}}2\sum_{j\ge0}\frac{(-u)^j}{(4A)^j j!}F_1^{(2j+1)}(0)
=e^{-\alpha u}\sum_{j\ge0}\frac{(2j+1)!}{(4A)^j}c_j\frac{u^j}{j!}.
\]
Since $P_{s,t}(q)=q^{-g}H_{T(s,t)}(q)$, this has the form \eqref{eq:positive-moments} with
\begin{equation}\label{eq:torus-positive-moments}
C=1,\qquad \lambda=g-\alpha=\frac{a^2}{4A},\qquad D_j=\frac{(2j+1)!}{(4A)^j}c_j.
\end{equation}
In particular, $c_0=D_0=1$.

We next show that
\begin{equation}\label{eq:positive-sine-bound}
c_j\ge\left(\frac A\pi\right)^2c_{j-1}\qquad(j\ge1).
\end{equation}
Put $z=(Ay/\pi)^2$. Euler's sine product gives
\[
K(y)=\prod_{n\ge1}\frac{(1-z/(sn)^2)(1-z/(tn)^2)}{1-z/n^2}=\frac{\displaystyle\prod_{h\ge1}(1-z/(Ah)^2)}{\displaystyle\prod_{\substack{r\ge1\\s\nmid r,\ t\nmid r}}(1-z/r^2)}.
\]
Here the second identity uses the coprimality of $s$ and $t$: factors with indices divisible by $s$ or $t$ cancel, except that a factor at each multiple of $A=st$ remains in the numerator.

The denominator contains $1-z$. It also contains the factor $1-z/(Ah-1)^2$ for every $h\ge1$, since neither $s$ nor $t$ divides $Ah-1$. Pair this factor with the numerator factor $1-z/(Ah)^2$. For $0<b<c$,
\[
\frac{1-z/c^2}{1-z/b^2}=1+\sum_{k\ge1}\frac{1-b^2/c^2}{b^{2k}}z^k,
\]
which has nonnegative coefficients. Thus each paired factor
\[
\frac{1-z/(Ah)^2}{1-z/(Ah-1)^2}
\]
has nonnegative coefficients, as do the remaining reciprocal factors $(1-z/r^2)^{-1}$. The products converge locally uniformly near $z=0$, and consequently
\[
(1-z)K(y)=\sum_{j\ge0}\beta_j z^j,\qquad \beta_0=1,\quad\beta_j\ge0.
\]
It follows that
\[
K(y)=\sum_{j\ge0}\left(\sum_{k=0}^j\beta_k\right)z^j,\qquad c_j=\left(\frac A\pi\right)^{2j}\sum_{k=0}^j\beta_k.
\]
Since the partial sums of the nonnegative $\beta_k$ are nondecreasing, \eqref{eq:positive-sine-bound} follows, and all $c_j$ are positive.

For $j\ge2$, \eqref{eq:torus-positive-moments} and \eqref{eq:positive-sine-bound} imply
\[
\frac{D_j}{D_{j-1}}=\frac{(2j)(2j+1)}{4A}\frac{c_j}{c_{j-1}}\ge\frac A{\pi^2}j\left(j+\frac12\right).
\]
As $A=st\ge6$ and $(j+1/2)/(j+1)\ge5/6$ for $j\ge2$,
\[
\frac{D_j}{D_{j-1}}\ge\frac{10}{\pi^2}\,\frac{j(j+1)}2>\frac{j(j+1)}2\ge S_j,
\]
where the strict inequality uses $\pi^2<10$.

It remains to check the condition at $j=1$. Expanding the sines at the origin yields
\[
K(y)=1+\frac{A^2-s^2-t^2}{6}y^2+O(y^4),
\]
so
\[
D_1=\frac{3!}{4A}c_1=\frac{A^2-s^2-t^2}{4A}=\alpha=g-\lambda>0.
\]
The positivity is immediate from $A^2-s^2-t^2=(s^2-1)(t^2-1)-1>0$. Since $g$ is an integer, $\lambda<g$ implies $g-\lfloor\lambda\rfloor\ge1$. Hence
\[
D_1=g-\lambda\ge1-(\lambda-\lfloor\lambda\rfloor)=1-\delta=S_1.
\]
Lemma~\ref{lem:positive-moments} now gives strict positivity for the reciprocal substitution, and the two compositions at the start of this section give the other cases. The Taylor expansion of $P_{s,t}$ lies in $\ZZ[[q-1]]$, and each substitution sends $q-1$ into $X\ZZ[[X]]$. Hence all three series have integer coefficients.
\end{proof}

\subsection*{AI disclosure}
Large language models were used to assist in checking the arguments presented and to tighten the exposition. The author takes full responsibility for the mathematical content of the paper.

\end{document}